\documentclass[11pt]{amsart}
\usepackage[T1]{fontenc}
\usepackage{lmodern}
\usepackage[letterpaper,top=1in,bottom=1in,left=1.10in,right=1.10in]{geometry}
\usepackage{amsmath,amssymb}
\usepackage{booktabs}
\usepackage{pgfplots}
\usepackage{placeins}
\pgfplotsset{compat=1.18}
\usepackage[hidelinks]{hyperref}

\numberwithin{equation}{section}
\newtheorem{theorem}{Theorem}[section]
\newtheorem{lemma}[theorem]{Lemma}
\newtheorem{proposition}[theorem]{Proposition}
\newtheorem{corollary}[theorem]{Corollary}
\theoremstyle{definition}
\newtheorem{example}[theorem]{Example}
\theoremstyle{remark}
\newtheorem{remark}[theorem]{Remark}

\DeclareMathOperator{\EP}{EP}
\DeclareMathOperator{\Fix}{Fix}

\DeclareMathOperator{\diag}{diag}
\newcommand{\R}{\mathbb{R}}
\newcommand{\ip}[2]{\langle #1,#2\rangle}
\newcommand{\norm}[1]{\lVert #1\rVert}

\title[Sharp vanishing-resolvent thresholds]{Sharp Vanishing-Resolvent Thresholds for\\
Viscosity Equilibrium and Split Fixed-Point Iterations}
\author[E. Sulaver]{Emma Sulaver}
\address[E. Sulaver]{Independent Researcher, Calgary, Alberta, Canada}
\email{emmasulaver@gmail.com}

\begin{document}

\begin{abstract}
We determine how fast the equilibrium resolvent parameter may vanish in
a viscosity iteration that alternates a monotone equilibrium resolvent
and a fixed-point correction. For general monotone bifunctions, the ratio
\(\alpha_n/r_n^2\to0\) preserves strong convergence to the viscosity-selected
common solution. For convex potential equilibria and variational inequalities
with a cocoercive field, the sufficient ratio improves to
\(\alpha_n/r_n\to0\). Both exponents are sharp over the corresponding
classes. The convergence results also allow irregular schedules whose
violations of each ratio bound carry finite total viscosity weight, and they
extend to a split iteration with independently vanishing relaxation
parameters. At a positive limiting value of \(\alpha_n/r_n^2\), we
identify the limiting point for a class of skew-adjoint equilibria and
linear fixed-point corrections. The limit is governed by
\(B^*(I-D)^{-1}B\), where \(B\) couples the fixed subspace to its
orthogonal complement and \(D\) describes the correction on the complement.
A rank-deficient split example tests the predicted limits and distinguishes
equilibrium feasibility from convergence to the viscosity-selected point.
\end{abstract}

\maketitle

\section{Introduction}\label{sec:intro}

Let \(C\) be a nonempty closed convex subset of a real Hilbert
space \(H\), and let \(\phi:C\times C\to\R\) be an equilibrium
bifunction. Its solution set is
\[
  \EP(\phi)=\{x\in C:\phi(x,y)\geq0\text{ for every }y\in C\}.
\]
Given a mapping \(T:C\to C\), we seek a point of
\(F=\EP(\phi)\cap\Fix(T)\). A contraction \(f:C\to C\) specifies
the selected point \(q=P_F f(q)\), where \(P_F\) denotes the
metric projection onto \(F\). For a constant \(f(x)=a\), the selected
point is \(P_Fa\). The related split problem imposes \(x\in\Fix(S)\)
and \(Ax\in\Fix(T)\) through a bounded linear map \(A\) between two
Hilbert spaces. Its fixed-point structure and Landweber corrections
are developed in \cite{CensorSegal2009,Cegielski2015}.

Equilibrium resolvents were developed systematically by Combettes and
Hirstoaga \cite{CombettesHirstoaga2005}. Takahashi and Takahashi combined
an equilibrium resolvent with viscosity approximation for nonexpansive
fixed-point constraints \cite{TakahashiTakahashi2007}. Yazdi and Hashemi Sababe
established strong convergence for an extragradient method for a common
equilibrium, split feasibility and fixed-point problem
\cite{YazdiHashemiSababe2021,YazdiHashemiSababe2023}. Their subsequent resolvent-based
work \cite{YazdiHashemiSababe2024} studies the two-stage update
\begin{equation}\label{eq:base-algorithm}
  u_n=Q_{r_n}x_n,\qquad
  x_{n+1}=\alpha_n f(x_n)+(1-\alpha_n)T u_n .
\end{equation}
Theorem~3.1 and the split result in Theorem~3.6 of
\cite{YazdiHashemiSababe2024} impose a positive lower bound on \(r_n\).
The lower bound enters when passing from a vanishing displacement
\(x_n-Q_{r_n}x_n\) to a vanishing normalized resolvent residual
\((x_n-Q_{r_n}x_n)/r_n\). This distinction is essential when \(r_n\)
approaches zero.

For a constant anchor, \eqref{eq:base-algorithm} includes
Halpern-type proximal iterations when \(T=I\) and includes two
resolvent evaluations when \(T\) is itself a resolvent. Inexact
single-resolvent Halpern methods and strongly convergent methods with
two resolvents are studied in
\cite{BoikanyoMorosanu2011,BoikanyoMorosanu2012}. Theorem~3.1 of
\cite{BoikanyoMorosanu2012} requires positive lower bounds on the two
resolvent parameters. The abstract jointly firmly nonexpansive
framework in \cite[Theorem~3.4]{Sipos2022} also uses a positive
lower bound on the resolvent-family parameter. Here the focus is the
relative scale of \(\alpha_n\) and \(r_n\) in the composition
\eqref{eq:base-algorithm} and the effect of that scale on the selected point.

The general convergence threshold is quadratic. The energy inequality
controls the square of the resolvent displacement, and the relevant
subsequences satisfy \(\norm{x_n-Q_{r_n}x_n}^2=O(\alpha_n)\).
This leads to \(\alpha_n=o(r_n^2)\). An additional
term of order \(r_n\) in the descent identifies first-order
structure. This yields \(\alpha_n=o(r_n)\) for convex potentials
and for cocoercive variational inequalities. A planar skew rotation
followed by an orthogonal projection and a scalar convex quadratic
give matching counterexamples at positive limiting ratios.

In the split setting, the proof tracks the equilibrium, source,
and target residuals separately, including when the Landweber
step and the source relaxation vanish. The critical regime is then
analyzed for skew-adjoint equilibria whose action sends the fixed subspace
into its orthogonal complement. This permits a formula for the
limiting point even when the normal correction is a nonselfadjoint
strict contraction. The numerical study uses the same updates
with several parameter schedules, including \(r_n=1\) as in the
illustration in \cite[Section~5]{YazdiHashemiSababe2024}.

\section{Preliminaries and descent estimates}\label{sec:prelim}

Weak convergence in \(H\) is denoted by \(\rightharpoonup\). We
use the standard equilibrium hypotheses from
\cite{CombettesHirstoaga2005,YazdiHashemiSababe2024}.
\begin{enumerate}
\item[\textup{(E1)}] \(\phi(x,x)=0\) for every \(x\in C\).
\item[\textup{(E2)}] \(\phi(x,y)+\phi(y,x)\leq0\) for all \(x,y\in C\).
\item[\textup{(E3)}] For all \(x,z,y\in C\),
  \(\limsup_{t\downarrow0}\phi((1-t)x+tz,y)\leq\phi(x,y)\).
\item[\textup{(E4)}] For each \(x\in C\), the function
  \(y\mapsto\phi(x,y)\) is convex and weakly lower semicontinuous on \(C\).
\end{enumerate}
For \(r>0\) the equilibrium resolvent \(Q_r:H\to C\) is
characterized by
\begin{equation}\label{eq:resolvent}
  u=Q_r x
  \quad\Longleftrightarrow\quad
  \phi(u,y)+r^{-1}\ip{y-u}{u-x}\geq0
  \quad\text{for every }y\in C .
\end{equation}
The equilibrium resolvent \(Q_r\) is firmly nonexpansive and
defined on all of \(H\) under \textup{(E1)--(E4)}. Its fixed-point
set is \(\EP(\phi)\), which is closed and convex
\cite{CombettesHirstoaga2005}.
For \(p\in\EP(\phi)\) and \(u\in C\), monotonicity yields
\(-\phi(u,p)\geq0\). Using \(y=p\) in \eqref{eq:resolvent}
and expanding the square gives
\begin{equation}\label{eq:resolvent-descent}
  \norm{Q_r x-p}^2
  \leq \norm{x-p}^2-\norm{x-Q_r x}^2
             -2r[-\phi(Q_r x,p)] .
\end{equation}

A map \(U:C\to C\) with nonempty fixed-point set is
\(\rho\)-strongly quasi-nonexpansive if
\[
  \norm{Ux-p}^2\leq\norm{x-p}^2-\rho\norm{x-Ux}^2
  \quad (x\in C,\ p\in\Fix(U))
\]
for some \(\rho>0\). It is \(\beta\)-demicontractive, with
\(0\leq\beta<1\), if the last term on the right is replaced by
\(+\beta\norm{x-Ux}^2\). We say \(I-U\) is demiclosed at zero
if \(z_j\rightharpoonup z\) in \(C\) and
\(z_j-Uz_j\to0\) imply \(z\in\Fix(U)\). If \(U\) is
quasi-nonexpansive, its fixed-point set is closed and convex.
For closedness, apply the defining inequality with fixed points
approaching a candidate fixed point in norm. For convexity,
let \(p=(1-t)p_1+tp_2\) for \(p_i\in\Fix(U)\). The identity
\[
  (1-t)\norm{Up-p_1}^2+t\norm{Up-p_2}^2
  =\norm{Up-p}^2+t(1-t)\norm{p_1-p_2}^2
\]
and quasi-nonexpansiveness give \(Up=p\).
If \(U\) is \(\beta\)-demicontractive, then for
\(U_\lambda=(1-\lambda)I+\lambda U\) and \(0<\lambda<1-\beta\),
\begin{equation}\label{eq:relaxed-descent}
  \norm{U_\lambda x-p}^2
  \leq\norm{x-p}^2-\lambda(1-\beta-\lambda)\norm{x-Ux}^2 .
\end{equation}
This follows by expanding the square of the convex combination.
Since \(\Fix(U_\lambda)=\Fix(U)\), the fixed-point set of a
demicontractive map is also closed and convex.

Throughout, the viscosity weights satisfy
\begin{equation}\label{eq:alpha}
  0<\alpha_n<1,\qquad \alpha_n\longrightarrow0,\qquad
  \sum_{n=0}^\infty \alpha_n=\infty .
\end{equation}
For a nonempty closed convex set \(F\subset C\) and a
\(\kappa\)-contraction \(f:C\to C\) with \(0\leq\kappa<1\),
\(P_F f\) has a unique fixed point \(q\). Its defining variational
inequality is
\begin{equation}\label{eq:selection}
  q\in F,\qquad
  \ip{f(q)-q}{z-q}\leq0\quad (z\in F).
\end{equation}

\begin{lemma}\label{lem:outer-descent}
Let \(x_{n+1}=\alpha_n f(x_n)+(1-\alpha_n)w_n\), with
\(x_n,w_n\in C\), and suppose
\(\norm{w_n-p}\leq\norm{x_n-p}\) for every \(p\in F\).
Then \(x_n\) and \(w_n\) are bounded. If
\[
  \norm{w_n-q}^2\leq\norm{x_n-q}^2-d_n,\qquad d_n\geq0 ,
\]
then, for \(a_n=\norm{x_n-q}^2\) and
\(h_n=2\ip{f(q)-q}{x_{n+1}-q}\), one has
\begin{equation}\label{eq:outer-descent}
  a_{n+1}\leq [1-(1-\kappa^2)\alpha_n]a_n
               +\alpha_n h_n-(1-\alpha_n)d_n.
\end{equation}
\end{lemma}
\begin{proof}
For \(p\in F\), the triangle inequality gives
\[
 \norm{x_{n+1}-p}
 \leq [1-(1-\kappa)\alpha_n]\norm{x_n-p}
            +\alpha_n\norm{f(p)-p}.
\]
Induction gives the bound
\(\max\{\norm{x_0-p},\norm{f(p)-p}/(1-\kappa)\}\) for
\(\norm{x_n-p}\), which also bounds \(\norm{w_n-p}\).
In the representation
\[
 x_{n+1}-q
 =\alpha_n(f(x_n)-f(q))+(1-\alpha_n)(w_n-q)
    +\alpha_n(f(q)-q),
\]
apply \(\norm{v+b}^2\leq\norm{v}^2+2\ip{b}{v+b}\)
to the last summand. Convexity of the squared norm, the contraction
bound, and the inequality for \(w_n\) give \eqref{eq:outer-descent}.
\end{proof}

For a nonnegative sequence \((\theta_n)\), consider the condition
\begin{equation}\label{eq:sparse-condition}
  \sum_{\{n:\,\theta_n\geq\varepsilon\}}\alpha_n<\infty
  \qquad\text{for every }\varepsilon>0 .
\end{equation}
It holds whenever \(\theta_n\to0\), and also permits occasional
large values at indices of finite total viscosity weight.

\begin{lemma}\label{lem:scalar}
Assume \eqref{eq:alpha}, and let \(a_n,d_n\geq0\) and \(h_n\) bounded
above satisfy
\[
 a_{n+1}\leq(1-\eta\alpha_n)a_n+\alpha_n h_n-(1-\alpha_n)d_n
 \qquad (0<\eta\leq1).
\]
Let \((\theta_n)\) satisfy \eqref{eq:sparse-condition}. Suppose every
subsequence with \(\theta_{n_j}\to0\) and
\(d_{n_j}=O(\alpha_{n_j})\) satisfies \(\limsup_j h_{n_j}\leq0\).
Then \(a_n\to0\).
\end{lemma}
\begin{proof}
Write \(b_n=h_n-(1-\alpha_n)d_n/\alpha_n\) and fix \(\tau>0\).
There exist \(N\) and \(\varepsilon>0\) such that
\(n\geq N\) and \(b_n>\tau\) imply \(\theta_n\geq\varepsilon\).
Otherwise there is a subsequence with \(b_{n_j}>\tau\) and
\(\theta_{n_j}\to0\). The upper bound on \(h_n\) and \(\alpha_n\to0\)
then give \(d_{n_j}=O(\alpha_{n_j})\), whereas
\(h_{n_j}\geq b_{n_j}>\tau\), a contradiction.
With \(M>0\) an upper bound on \(b_n\), we now have
\[
 a_{n+1}\leq (1-\eta\alpha_n)a_n+\tau\alpha_n+
                 M\alpha_n\mathbf{1}_{\{\theta_n\geq\varepsilon\}}
 \quad(n\geq N).
\]
For \(e_n=(a_n-\tau/\eta)_+\), this is a recursion of the form
\(e_{n+1}\leq(1-\eta\alpha_n)e_n+\xi_n\), where
\(\sum_n \xi_n<\infty\). Iteration from any \(m\geq N\) gives
\(\limsup_n e_n\leq\sum_{j\geq m}\xi_j\), since
\(\prod_{j=m}^{n-1}(1-\eta\alpha_j)\to0\).
First let \(m\to\infty\), and then let \(\tau\downarrow0\).
\end{proof}

\begin{lemma}\label{lem:equilibrium-tests}
Let \(p\in\EP(\phi)\), \(u_j=Q_{r_j}x_j\), and
\(u_j\rightharpoonup u\). If \((x_j-u_j)/r_j\to0\), then
\(u\in\EP(\phi)\).

Suppose instead that \(p\) satisfies the following implication for
weakly convergent sequences in \(C\).
\begin{equation}\label{eq:identification}
 z_j\rightharpoonup z,\qquad -\phi(z_j,p)\to0
 \quad\Longrightarrow\quad z\in\EP(\phi).
\end{equation}
Then \(-\phi(u_j,p)\to0\) also implies \(u\in\EP(\phi)\).
\end{lemma}
\begin{proof}
By \textup{(E2)} and \eqref{eq:resolvent}, for \(y\in C\),
\(\phi(y,u_j)\leq r_j^{-1}\ip{y-u_j}{u_j-x_j}\).
This gives \(\phi(y,u)\leq0\) by \textup{(E4)} and boundedness
of \(u_j\). For \(0<t<1\), put \(u_t=(1-t)u+ty\).
By \textup{(E1)} and \textup{(E4)},
\[
  0=\phi(u_t,u_t)\leq(1-t)\phi(u_t,u)+t\phi(u_t,y)
  \leq t\phi(u_t,y).
\]
Letting \(t\downarrow0\) in \textup{(E3)} gives \(\phi(u,y)\geq0\).
The second assertion is \eqref{eq:identification} applied to \(u_j\).
\end{proof}

\section{Vanishing resolvent parameters}\label{sec:thresholds}

\begin{theorem}\label{thm:main}
Let \(\phi\) satisfy \textup{(E1)--(E4)} and let \(T:C\to C\)
be strongly quasi-nonexpansive with \(I-T\) demiclosed at zero.
Suppose \(F=\EP(\phi)\cap\Fix(T)\ne\varnothing\).
Use \eqref{eq:base-algorithm} with \(x_0\in C\), a contraction
\(f:C\to C\), the weights \eqref{eq:alpha}, and parameters \(r_n>0\).
Set \(q=P_Ff(q)\). The following two choices of exponent are valid.
\begin{enumerate}
\item With \(m=2\), use only the assumptions above.
\item With \(m=1\), in addition assume \eqref{eq:identification}
      holds at \(p=q\).
\end{enumerate}
If \eqref{eq:sparse-condition} holds with
\(\theta_n=\alpha_n/r_n^{m}\), then both \(x_n\) and \(u_n\)
converge strongly to \(q\).
\end{theorem}
\begin{proof}
The set \(F\) is closed and convex, so \(q\) is well defined.
Apply \eqref{eq:resolvent-descent} and the defining inequality
of \(T\) successively with \(w_n=Tu_n\). For every \(p\in F\)
we obtain \(\norm{w_n-p}\leq\norm{x_n-p}\). At \(p=q\),
Lemma~\ref{lem:outer-descent} applies with
\[
 d_n=\norm{x_n-u_n}^2+\rho\norm{u_n-Tu_n}^2
                     +2r_n[-\phi(u_n,q)] ,
\]
where \(\rho>0\) is the coefficient of strong
quasi-nonexpansiveness. The sequences \(x_n,w_n,u_n\) are bounded,
and \(h_n\) in \eqref{eq:outer-descent} is bounded.

Take any subsequence \(n_j\) as in Lemma~\ref{lem:scalar}.
The first two terms in \(d_{n_j}\) imply that
\(x_{n_j}-u_{n_j}\to0\) and \(u_{n_j}-Tu_{n_j}\to0\).
Also \(x_{n_j+1}-Tu_{n_j}=\alpha_{n_j}(f(x_{n_j})-Tu_{n_j})\to0\).
Pass to a further subsequence along which \(h_{n_j}\) attains its
limsup and \(u_{n_j}\rightharpoonup z\). Then
\(x_{n_j+1}\rightharpoonup z\) and \(z\in\Fix(T)\) by demiclosedness.
When \(m=2\),
\[
   \frac{\norm{x_{n_j}-u_{n_j}}}{r_{n_j}}
       =O\!\left(\frac{\sqrt{\alpha_{n_j}}}{r_{n_j}}\right)
       \longrightarrow0 .
\]
When \(m=1\), the last term of \(d_{n_j}\) gives
\(-\phi(u_{n_j},q)=O(\alpha_{n_j}/r_{n_j})\to0\).
Lemma~\ref{lem:equilibrium-tests} places \(z\) in \(\EP(\phi)\)
in both cases. By \eqref{eq:selection}, the subsequential
limsup of \(h_{n_j}\) is \(2\ip{f(q)-q}{z-q}\leq0\).
Lemma~\ref{lem:scalar} gives \(x_n\to q\).
Finally, \(\norm{u_n-q}\leq\norm{x_n-q}\) gives \(u_n\to q\).
\end{proof}

\begin{corollary}\label{cor:first-order}
In Theorem~\ref{thm:main}, the exponent \(m=1\) applies in each
of the following cases.
\begin{enumerate}
\item \(\phi(x,y)=g(y)-g(x)\) for a real-valued convex,
      weakly lower semicontinuous function \(g\) on \(C\).
\item \(\phi(x,y)=\ip{Bx}{y-x}\) for a cocoercive
      map \(B:C\to H\), meaning there is \(\nu>0\) such that
      \(\ip{Bx-By}{x-y}\geq\nu\norm{Bx-By}^2\) on \(C\).
\item \(\phi\) is strongly monotone in the sense that
      \(\phi(x,y)+\phi(y,x)\leq-\mu\norm{x-y}^2\)
      for some \(\mu>0\) and all \(x,y\in C\).
\end{enumerate}
\end{corollary}
\begin{proof}
It suffices to verify \eqref{eq:identification} at every
\(p\in\EP(\phi)\). In the first case, \(\EP(\phi)=\arg\min_C g\)
and \(-\phi(z,p)=g(z)-g(p)\). Weak lower semicontinuity gives
\eqref{eq:identification}. Here \(Q_r\) is the proximal map
of \(g\) with the constraint \(C\), and the additional term in
\eqref{eq:resolvent-descent} is \(2r[g(Q_r x)-\min_C g]\).

In the second case, for \(z\in C\),
\begin{equation}\label{eq:cocoercive-gap}
 -\phi(z,p)=\ip{Bz}{z-p}
 \geq \nu\norm{Bz-Bp}^2+\ip{Bp}{z-p}.
\end{equation}
Both terms on the right are nonnegative because \(p\) solves
the variational inequality. If \(z_j\rightharpoonup z\) and
\(-\phi(z_j,p)\to0\), then \(Bz_j\to Bp\) and
\(\ip{Bp}{z-p}=0\). Furthermore,
\(\nu\norm{Bz_j-Bz}^2\leq\ip{Bz_j-Bz}{z_j-z}\to0\),
so \(Bz=Bp\). For each \(y\in C\) this gives
\(\ip{Bz}{y-z}=\ip{Bp}{y-p}\geq0\).
In the third case \(-\phi(z_j,p)\geq\mu\norm{z_j-p}^2\),
so the weak limit is \(p\).
\end{proof}

\begin{remark}\label{rem:sparse}
Theorem~\ref{thm:main} includes both the positive lower bound in
\cite[Theorem~3.1]{YazdiHashemiSababe2024} and parameters tending
to zero. It also covers schedules with arbitrarily large ratios
on sparse sets of iterations. For example, let
\(\alpha_n=(n+2)^{-1}\), let \(r_n=(n+2)^{-1/3}\) except when \(n\)
is a power of two, and use \(r_n=(n+2)^{-2}\) at those indices.
Away from the exceptional indices, \(\alpha_n/r_n^2\to0\).
The sum of \(\alpha_n\) over the exceptional indices is finite,
so \eqref{eq:sparse-condition} holds for \(m=2\).
\end{remark}

\section{Split equilibrium and fixed-point constraints}\label{sec:split}

Let \(H_1,H_2\) be real Hilbert spaces, and let \(A:H_1\to H_2\)
be a nonzero bounded linear operator with adjoint \(A^*\).
Let \(S:H_1\to H_1\) and \(T:H_2\to H_2\) be source and target
maps. For \(\phi:H_1\times H_1\to\R\), put
\begin{equation}\label{eq:split-set}
  F=\EP(\phi)\cap\Fix(S)\cap A^{-1}(\Fix(T)).
\end{equation}
The equilibrium resolvent is followed by a Landweber correction
and a source update.
\begin{align}
 u_n &=Q_{r_n}x_n,  \notag\\
 v_n &=u_n-\gamma_n A^*(I-T)Au_n,  \notag\\
 x_{n+1}&=\alpha_n f(x_n)+(1-\alpha_n)U_n v_n .
 \label{eq:split-algorithm}
\end{align}
The formula is the split iteration of
\cite[Theorem~3.6]{YazdiHashemiSababe2024} when \(\gamma_n\)
is fixed and \(U_n=S\). We allow the Landweber step and,
when the source map is relaxed, its relaxation to vary.

\begin{theorem}\label{thm:split}
Suppose \(F\ne\varnothing\), \(\phi\) satisfies
\textup{(E1)--(E4)} with \(C=H_1\), and \(I-S\) and \(I-T\) are
demiclosed at zero. Let \(f:H_1\to H_1\) be a contraction.
Suppose \(T\) is \(\beta\)-demicontractive and
\begin{equation}\label{eq:gamma}
  0<\gamma_n\leq\overline{\gamma}
  <(1-\beta)/\norm{A}^2.
\end{equation}
Choose one of the following source updates.
\begin{enumerate}
\item If \(S\) is strongly quasi-nonexpansive, use \(U_n=S\)
      and set \(\ell_n=1\).
\item If \(S\) is \(\sigma\)-demicontractive, use
      \(U_n=(1-\lambda_n)I+\lambda_n S\), where
      \(0<\lambda_n\leq\overline{\lambda}<1-\sigma\), and
      set \(\ell_n=\lambda_n\).
\end{enumerate}
Let \(m=2\), or let \(m=1\) if \eqref{eq:identification}
holds at \(p=q=P_Ff(q)\). Suppose \eqref{eq:alpha} holds and
\eqref{eq:sparse-condition} is satisfied with
\begin{equation}\label{eq:joint-scale}
  \theta_n=\max\!\left\{\frac{\alpha_n}{r_n^m},
                          \frac{\alpha_n}{\gamma_n},
                          \frac{\alpha_n}{\ell_n}\right\}.
\end{equation}
Then \(x_n,u_n,v_n\) in \eqref{eq:split-algorithm}
converge strongly to \(q\).
\end{theorem}
\begin{proof}
The set \(F\) is closed and convex by the properties of the
individual fixed-point sets and the continuity of \(A\).
For \(p\in F\) and \(z\in H_1\), write \(t=(I-T)Az\).
The demicontractivity inequality, expanded at \(Az\) and \(Ap\),
gives \(2\ip{t}{Az-Ap}\geq(1-\beta)\norm{t}^2\). Thus
\begin{align*}
 \norm{z-\gamma_n A^*t-p}^2
 &\leq \norm{z-p}^2
       -\gamma_n(1-\beta-\gamma_n\norm{A}^2)\norm{t}^2 \\
 &\leq\norm{z-p}^2-c_T\gamma_n\norm{t}^2,
\end{align*}
where \(c_T=1-\beta-\overline{\gamma}\norm{A}^2>0\).
For the source update, either its strong quasi-nonexpansiveness
or \eqref{eq:relaxed-descent} gives a constant \(c_S>0\)
such that
\[
 \norm{U_n v_n-p}^2\leq\norm{v_n-p}^2
                        -c_S\ell_n\norm{v_n-Sv_n}^2.
\]
Together with \eqref{eq:resolvent-descent}, these inequalities
give the hypothesis of Lemma~\ref{lem:outer-descent} with
\(w_n=U_n v_n\) and
\begin{equation}\label{eq:split-dissipation}
\begin{split}
 d_n={}&\norm{x_n-u_n}^2+2r_n[-\phi(u_n,q)]\\
       &+c_T\gamma_n\norm{(I-T)Au_n}^2
        +c_S\ell_n\norm{v_n-Sv_n}^2 .
\end{split}
\end{equation}
All four sequences \(x_n,u_n,v_n,w_n\) are bounded.
On a subsequence with \(\theta_{n_j}\to0\) and
\(d_{n_j}=O(\alpha_{n_j})\), the two residuals in the
second line of \eqref{eq:split-dissipation} tend to zero.
Consequently \(v_{n_j}-u_{n_j}\to0\) by \eqref{eq:gamma}
and \(w_{n_j}-v_{n_j}\to0\) by the definition of \(U_n\).
Also \(x_{n_j}-u_{n_j}\to0\) and \(x_{n_j+1}-w_{n_j}\to0\).

Pass to a further subsequence realizing the limsup of \(h_{n_j}\)
with \(u_{n_j}\rightharpoonup z\). Then \(v_{n_j}\rightharpoonup z\),
\(Au_{n_j}\rightharpoonup Az\), and \(x_{n_j+1}\rightharpoonup z\).
Demiclosedness gives \(z\in\Fix(S)\) and \(Az\in\Fix(T)\).
The first line of \eqref{eq:split-dissipation}, together with
\(\alpha_{n_j}/r_{n_j}^m\to0\), gives either the convergence
of the normalized resolvent residual or of the scalar quantity
\(-\phi(u_{n_j},q)\), exactly as in Theorem~\ref{thm:main}.
Lemma~\ref{lem:equilibrium-tests} gives \(z\in\EP(\phi)\).
Hence \(\limsup_j h_{n_j}\leq0\) by \eqref{eq:selection}.
Lemma~\ref{lem:scalar} gives \(x_n\to q\), and the distance
inequalities for \(u_n,v_n\) give their convergence to \(q\).
\end{proof}

\begin{corollary}\label{cor:split-null}
Let \(B_i:H_i\rightrightarrows H_i\) be maximally monotone
for \(i=1,2\). In Theorem~\ref{thm:split}, take
\(S=(I+\tau_1 B_1)^{-1}\) and \(T=(I+\tau_2 B_2)^{-1}\)
for fixed \(\tau_i>0\). Then the selected limit solves
\[
  x\in\EP(\phi),\qquad 0\in B_1x,\qquad 0\in B_2(Ax).
\]
The first source update is valid, and the upper bound in
\eqref{eq:gamma} is \(1/\norm{A}^2\).
\end{corollary}
\begin{proof}
Maximally monotone resolvents are firmly nonexpansive and their
fixed points are the respective zeros of \(B_i\).
A firmly nonexpansive map is \(1\)-strongly quasi-nonexpansive
and is \(0\)-demicontractive. The demiclosedness principle for
nonexpansive maps applies \cite{BauschkeCombettes2017}.
\end{proof}

\section{Sharpness of the scale conditions}\label{sec:sharpness}

\begin{lemma}\label{lem:scalar-limit}
Let \eqref{eq:alpha} hold, let \(t_n>0\) with \(t_n\to0\), and
suppose \(\alpha_n/t_n\to c\in[0,\infty]\).
Then the scalar iteration
\[
  s_{n+1}=\alpha_n+\frac{1-\alpha_n}{1+t_n}s_n
\]
converges to \(c/(1+c)\), with value \(1\) for \(c=\infty\).
\end{lemma}
\begin{proof}
Put \(\delta_n=(\alpha_n+t_n)/(1+t_n)\).
The iteration has the form
\(s_{n+1}=(1-\delta_n)s_n+\delta_n(\alpha_n/\delta_n)\).
Since \(\delta_n\geq\alpha_n\), the sum of \(\delta_n\)
diverges. Also \(\alpha_n/\delta_n\to c/(1+c)\).
Subtract this limit, take absolute values, and iterate the
resulting inequality. For every \(\varepsilon>0\) the input
term is eventually bounded in absolute value by
\(\varepsilon\delta_n\), which gives a limiting error at most
\(\varepsilon\).
\end{proof}

\begin{example}[Quadratic scale for a skew equilibrium]\label{ex:skew}
Take \(C=H=\R^2\), write \(e_1=(1,0)\), and define
\[
 K(x_1,x_2)=(-x_2,x_1),\qquad
 \phi(x,y)=\ip{Kx}{y-x},\qquad
 T=P_{\R e_1},\qquad f\equiv e_1 .
\]
The bifunction satisfies \textup{(E1)--(E4)} by skew-adjointness
and continuity of \(K\), and \(\EP(\phi)=\ker K=\{0\}\).
Also \(T\) is firmly nonexpansive and \(I-T\) is demiclosed at zero.
On \(H\), the defining inequality \eqref{eq:resolvent} is
equivalent to \((I+rK)u=x\). If \(x_0\in\R e_1\) then
\(x_n=s_n e_1\), and
\begin{equation}\label{eq:skew-scalar}
 T(I+r_nK)^{-1}x_n=\frac{s_n}{1+r_n^2}e_1,\qquad
 s_{n+1}=\alpha_n+\frac{1-\alpha_n}{1+r_n^2}s_n .
\end{equation}
If \(r_n\to0\) and \(\alpha_n/r_n^2\to c\in(0,\infty]\), the
limit is \([c/(1+c)]e_1\), outside the common
solution set, by Lemma~\ref{lem:scalar-limit}. The resolvent
decreases the component along the fixed line by a factor
\((1+r_n^2)^{-1}\) after projection. This gives a correction of
order \(r_n^2\) even though the unprojected resolvent has a term
of order \(r_n\). The same example is realized in
\eqref{eq:split-algorithm} by choosing \(S=P_{\R e_1}\) and
the identity as the target map.
\end{example}

\begin{example}[First-order scale for a convex potential]\label{ex:potential}
Let \(C=H=\R\), \(g(x)=x^2/2\), \(\phi(x,y)=g(y)-g(x)\),
\(T=I\), and \(f\equiv1\). Here \(F=\{0\}\) and
\(Q_r x=x/(1+r)\), so the recurrence in
Lemma~\ref{lem:scalar-limit} has \(t_n=r_n\).
If \(r_n\to0\) and \(\alpha_n/r_n\to c\in(0,\infty]\),
the limit is \(c/(1+c)\). This case also has a cocoercive
variational inequality representation with field \(B=I\),
which generates the same resolvent.
\end{example}

\begin{corollary}[Power schedules]\label{cor:power}
Fix \(a,b>0\), \(0<\xi\leq1\), and \(\zeta>0\).
Use \(\alpha_n=a(n+n_0)^{-\xi}\) and
\(r_n=b(n+n_0)^{-\zeta}\), with \(n_0\) chosen so that
\(\alpha_n<1\). For a uniform guarantee over the class in
Theorem~\ref{thm:main}, the sharp boundary is \(\xi=2\zeta\).
For the classes in Corollary~\ref{cor:first-order}, the sharp
boundary is \(\xi=\zeta\). Above the applicable boundary
in \(\xi\), strong convergence to \(q\) holds. At the
boundary and below it, the corresponding example can fail.
\end{corollary}
\begin{proof}
The ratio \(\alpha_n/r_n^m\) is
\((a/b^m)(n+n_0)^{m\zeta-\xi}\).
It tends to zero when \(\xi>m\zeta\) and to \(a/b^m\)
or \(\infty\) when \(\xi\leq m\zeta\). Apply
Theorem~\ref{thm:main} and Examples~\ref{ex:skew}
and~\ref{ex:potential}. The latter example also meets the
strongly monotone bifunction hypothesis by the equivalent
representation \(\phi(x,y)=x(y-x)\).
\end{proof}

\begin{proposition}\label{prop:split-sharp}
The exponents of the Landweber and source relaxation parameters
in \eqref{eq:joint-scale} are sharp when the corresponding ratios
have positive limits. More precisely, for either
\(t_n=\gamma_n\to0\) or \(t_n=\lambda_n\to0\), there is a
scalar problem covered by the operator assumptions of
Theorem~\ref{thm:split} with \(F=\{0\}\) for which
\(\alpha_n/t_n\to c\in(0,\infty]\) gives \(x_n\to c/(1+c)\).
\end{proposition}
\begin{proof}
Let \(A=I\), \(f\equiv1\), and \(\phi=0\) on the real line, so
\(Q_r=I\) for every \(r>0\). For the Landweber step, take
\(S=I\) and \(T=0\). For the source relaxation, take
\(S=0\), \(T=I\), and use \(U_n=(1-\lambda_n)I\).
Both cases give
\[
 x_{n+1}=\alpha_n+(1-\alpha_n)(1-t_n)x_n .
\]
Choose the other relaxation parameter fixed in its
admissible interval whenever it is used. Because
\(1-t_n=1/(1+t_n/(1-t_n))\), apply
Lemma~\ref{lem:scalar-limit} and
\(\alpha_n/(t_n/(1-t_n))\to c\).
\end{proof}

For arbitrary schedules, the sufficient condition
\eqref{eq:sparse-condition} is broader than a pointwise ratio condition.
Remark~\ref{rem:sparse} gives strong convergence in the presence
of unbounded ratios. The boundary in Corollary~\ref{cor:power}
and the positive-ratio counterexamples specify the sense in
which sharpness is asserted.

\section{The limit at the quadratic scale}\label{sec:critical}

Let \(H=X\oplus Y\), where \(X,Y\) are real Hilbert spaces.
Let \(B:X\to Y\) be bounded and linear and let
\(C_0:Y\to Y\) be bounded and skew-adjoint. Consider
\begin{equation}\label{eq:block-model}
 K=\begin{pmatrix}0&-B^*\\ B&C_0\end{pmatrix},
 \qquad W=\begin{pmatrix}I&0\\0&D\end{pmatrix},
 \qquad \norm{D}<1 ,
\end{equation}
with \(D:Y\to Y\) bounded and linear. Here \(K\)
is skew-adjoint, the equilibrium bifunction is
\(\phi(z,w)=\ip{Kz}{w-z}\) on \(H\), and
\(R_r=Q_r=(I+rK)^{-1}\).
The upper-left block of \(K\) vanishes, so \(K\) sends
\(X\oplus\{0\}\) into \(\{0\}\oplus Y\).
The fixed-point correction \(W\) fixes \(X\oplus\{0\}\)
and strictly contracts the orthogonal complement. The common
solution set is \(\ker B\oplus\{0\}\).

This model includes linear split corrections
\(W=S(I-\gamma A^*(I-T)A)\) that strictly contract
the orthogonal complement of their fixed subspace.
For such a correction under the assumptions of
Theorem~\ref{thm:split}, the source and Landweber descent
inequalities give \(\Fix(W)=\Fix(S)\cap A^{-1}\Fix(T)\).
To see why the block diagonal form is natural, let a
linear contraction fix \(X\oplus\{0\}\) pointwise.
For each fixed vector \(v\), the positive operator \(I-W^*W\)
has \(\ip{(I-W^*W)v}{v}=0\). Hence \(W^*Wv=v\)
and \(W^*v=v\), so the orthogonal complement of the fixed
subspace is invariant.

Write \(f_X(x,y)\), \(f_Y(x,y)\) for the coordinates of a
contraction \(f:H\to H\) and set \(g(x)=f_X(x,0)\).
Define the bounded linear operator on \(X\)
\begin{equation}\label{eq:effective}
  G=B^*(I-D)^{-1}B .
\end{equation}
The inverse exists by \(\norm{D}<1\). For \(u=(I-D)^{-1}Bx\),
\begin{equation}\label{eq:effective-positive}
 \ip{Gx}{x}
 =\ip{u}{(I-D)u}
 \geq (1-\norm{D})\norm{u}^2
 \geq \frac{1-\norm{D}}{(1+\norm{D})^2}\norm{Bx}^2 .
\end{equation}
Consequently \(G\) is monotone and \(\ker G=\ker B\),
also when \(D\) is nonselfadjoint.

\begin{theorem}\label{thm:critical}
Assume \eqref{eq:block-model}, \eqref{eq:alpha}, and
\[
 r_n\to0,\qquad r_n>0,\qquad
 \frac{r_{n+1}}{r_n}\to1,\qquad
 \frac{\alpha_n}{r_n^2}\to c\in(0,\infty).
\]
Starting from any \(z_0\in H\), define \(z_n=(x_n,y_n)\) by
\begin{equation}\label{eq:block-algorithm}
   z_{n+1}=\alpha_n f(z_n)+(1-\alpha_n)W R_{r_n}z_n .
\end{equation}
Then \(z_n\to(x_c,0)\) strongly, where \(x_c\) is the unique
solution of
\begin{equation}\label{eq:critical-limit}
  Gx_c+c(x_c-g(x_c))=0 .
\end{equation}
Moreover,
\begin{equation}\label{eq:normal-corrector}
   \frac{y_n}{r_n}+(I-D)^{-1}DBx_n\longrightarrow0 .
\end{equation}
If \(f\equiv(a_X,a_Y)\), then
\(x_c=c(cI+G)^{-1}a_X\).
\end{theorem}
\begin{proof}
Let \(\kappa<1\) be the contraction constant of \(f\).
The origin is fixed by \(W R_{r_n}\), and both factors
are nonexpansive, so \(z_n\) is bounded by the argument
in Lemma~\ref{lem:outer-descent}. We use the expansion
\begin{equation}\label{eq:resolvent-expansion}
  R_r z=z-rKz+r^2K^2z+O(r^3)
\end{equation}
uniformly for \(z\) in bounded sets. The error is
\(-r^3 R_r K^3z\) and \(\norm{R_r}\leq1\).
All vector-valued \(O\) and \(o\) estimates below are in norm.

Since \(\alpha_n=O(r_n^2)\), the second coordinate
of \eqref{eq:block-algorithm} gives
\(y_{n+1}=D y_n+O(r_n)\).
Dividing by \(r_{n+1}\) yields a uniform bound on
\(\norm{y_n}/r_n\), since the coefficient
\(\norm{D}\,r_n/r_{n+1}\) is eventually strictly less than one.
In particular \(y_n=O(r_n)\).
The first coordinate of \eqref{eq:resolvent-expansion} now yields
\begin{equation}\label{eq:tangent-expansion}
 P_X R_{r_n}z_n
  =x_n+r_n B^*y_n-r_n^2B^*B x_n+O(r_n^3),
\end{equation}
where \(P_X\) denotes extraction of the \(X\) coordinate.
Thus \(x_{n+1}-x_n=O(r_n^2)\). The second coordinate,
to first order, gives
\[
 y_{n+1}=D(y_n-r_n Bx_n)+O(r_n^2).
\]
Put \(b(x)=-(I-D)^{-1}DBx\), so
\(b(x)=D(b(x)-Bx)\). With \(e_n=y_n/r_n-b(x_n)\),
division by \(r_{n+1}\) in the last recurrence gives
\(e_{n+1}=D e_n+o(1)\). This uses boundedness of \(e_n\),
continuity of \(b\), \(x_{n+1}-x_n\to0\), and
\(r_n/r_{n+1}\to1\). Since \(\norm{D}<1\), this gives
\(e_n\to0\) and proves \eqref{eq:normal-corrector}.

Substitute \(y_n=r_n b(x_n)+o(r_n)\) in
\eqref{eq:tangent-expansion}. As \(b(x)-Bx=-(I-D)^{-1}Bx\),
\[
  P_X R_{r_n}z_n=x_n-r_n^2 G x_n+o(r_n^2).
\]
Also \(f_X(x_n,y_n)-g(x_n)\to0\) by the contraction bound.
The iteration on the first coordinate takes the form
\begin{equation}\label{eq:effective-step}
  x_{n+1}=x_n-\alpha_n L_c x_n+\alpha_n\varepsilon_n,
  \qquad L_c=I-g+c^{-1}G,\qquad \varepsilon_n\to0 .
\end{equation}
By \eqref{eq:effective-positive}, \(L_c\) is strongly
monotone with modulus \(1-\kappa\) and is Lipschitz, say with
constant \(L\). For sufficiently small \(s>0\), the
map \(I-sL_c\) is a contraction because its Lipschitz
constant is bounded by
\(\sqrt{1-2s(1-\kappa)+s^2L^2}\). The contraction
principle gives the unique zero \(x_c\) of \(L_c\).
For all sufficiently large \(n\), \eqref{eq:effective-step}
gives
\[
 \norm{x_{n+1}-x_c}\leq
 \bigl[1-\tfrac12(1-\kappa)\alpha_n\bigr]\norm{x_n-x_c}
 +\alpha_n\norm{\varepsilon_n}.
\]
The scalar comparison in Lemma~\ref{lem:scalar-limit}
gives strong convergence of \(x_n\), and \(y_n=O(r_n)\)
converges strongly to zero. For a constant anchor,
\eqref{eq:critical-limit} is linear and gives the stated formula.
\end{proof}

The normal block \(D\) contributes to \(G\) through the
first-order normal displacement \eqref{eq:normal-corrector}.
The skew block \(C_0\) contributes only to higher-order terms
in the expansion that determines \(G\). If \(D\) is self-adjoint
and \(f\) is constant, the critical point \(x_c\) minimizes
\(\tfrac12\ip{Gx}{x}+\tfrac c2\norm{x-a_X}^2\) on \(X\).

\begin{corollary}\label{cor:critical-general}
Under \eqref{eq:block-model} and \eqref{eq:alpha}, let \(r_n>0\).
The following limits hold for \eqref{eq:block-algorithm}.
\begin{enumerate}
\item If \(\alpha_n/r_n^2\to0\), the limit is the viscosity
      solution on \(\ker B\oplus\{0\}\).
\item If \(r_n\to0\), \(r_{n+1}/r_n\to1\),
      \(\alpha_n/r_n^2\to\infty\), and \(f_Y(x,0)=0\)
      for every \(x\in X\), the limit is
      \((x_\infty,0)\), where \(x_\infty=g(x_\infty)\).
\end{enumerate}
For the family \(x_c\) in \eqref{eq:critical-limit},
\(x_c\to q_X\) as \(c\downarrow0\), where
\(q_X=P_{\ker B}g(q_X)\), and \(x_c\to x_\infty\)
as \(c\to\infty\).
\end{corollary}
\begin{proof}
Writing \(\rho=\norm{D}\), for each \(p=(p_X,0)\) one has
\[
  \norm{z-p}^2-\norm{Wz-p}^2\geq(1-\rho^2)\norm{y}^2
  \geq \frac{1-\rho}{1+\rho}\norm{z-Wz}^2
  \quad(z=(x,y)).
\]
Also \(I-W\) is demiclosed at zero by bounded linearity.
Theorem~\ref{thm:main} proves the first part.
For the second part, \(f_Y(x,0)=0\) implies
\(\norm{f_Y(x_n,y_n)}\leq\kappa\norm{y_n}\).
The second coordinate of \eqref{eq:block-algorithm}
then gives \(\norm{y_{n+1}}\leq(\rho+\kappa\alpha_n)
\norm{y_n}+O(r_n)\) and hence \(y_n=O(r_n)\).
The first coordinate of \(R_{r_n}z_n-z_n\) is \(O(r_n^2)\)
by \eqref{eq:tangent-expansion}.
It follows that \(x_{n+1}=(1-\alpha_n)x_n+\alpha_n g(x_n)
+o(\alpha_n)\). The contraction of \(g\) and
\eqref{eq:alpha} give \(x_n\to x_\infty\).

For the behavior of \(x_c\) as \(c\downarrow0\),
test \eqref{eq:critical-limit} against \(x_c-q_X\) and
use monotonicity of \(G\), \(Gq_X=0\), and the
contraction of \(g\). This gives
\[
 (1-\kappa)\norm{x_c-q_X}^2\leq
   \ip{g(q_X)-q_X}{x_c-q_X}.
\]
In particular \(x_c\) is bounded, and
\(Gx_c=c(g(x_c)-x_c)\to0\). Every weak cluster point
along \(c\downarrow0\) therefore lies in \(\ker G=\ker B\).
The defining inequality for \(q_X\) now implies
\(\norm{x_c-q_X}\to0\) by the displayed estimate.
For \(c\to\infty\), use the strong monotonicity of \(L_c\) at
\(x_c\) and \(x_\infty\) to obtain
\(
  (1-\kappa)\norm{x_c-x_\infty}\leq c^{-1}\norm{Gx_\infty}
\).
\end{proof}

\begin{remark}\label{rem:exact-projection}
When \(D=0\) and \(C_0=0\), the compressed resolvent on \(X\)
has the exact form
\begin{equation}\label{eq:exact-compression}
  P_X R_r(x,0)=(I+r^2 B^*B)^{-1}x .
\end{equation}
Indeed if \(R_r(x,0)=(u,v)\), then
\(u-rB^*v=x\) and \(v+rBu=0\).
If \(z_0\in X\oplus\{0\}\) and \(f\) leaves this subspace
invariant, \eqref{eq:block-algorithm} remains in it.
In that case the critical conclusion holds without
\(r_{n+1}/r_n\to1\). To see this, apply the update on \(X\)
to the solution \(x_c\) of \eqref{eq:critical-limit}.
Its one-step displacement is
\[
 \alpha_n(g(x_c)-x_c)-
 (1-\alpha_n)r_n^2(I+r_n^2G)^{-1}Gx_c=o(\alpha_n)
 \qquad(G=B^*B).
\]
The update is a contraction with constant at most
\(1-(1-\kappa)\alpha_n\), so the comparison in
Theorem~\ref{thm:critical} gives convergence. Formula
\eqref{eq:exact-compression} exhibits the origin of the quadratic
scale in Example~\ref{ex:skew}.
\end{remark}

\section{Numerical experiments}\label{sec:numerical}

Set \(\alpha_n=(n+2)^{-1}\), \(r_n=(n+2)^{-\zeta}\), and
\(s_0=0\) in the recurrences of Examples~\ref{ex:skew}
and~\ref{ex:potential}. Since the two recurrences agree whenever
the value of \(m\zeta\) agrees, the paired exponents in
Table~\ref{tab:scalar} produce the same data. At the boundary
the limit is \(1/2\). On the fast-decay side, the viscosity
anchor becomes dominant and the limit is \(1\).

\begin{table}[htbp]
\centering
\begin{tabular}{@{}ccrrc@{}}
\toprule
Skew \(\zeta\) & Potential \(\zeta\) & \(s_{100}\) &
 \(s_{100\,000}\) & Predicted limit\\
\midrule
\(1/4\) & \(1/2\) & 0.104440 & 0.003167 & \(0\) \\
\(1/2\) & \(1\)   & 0.509610 & 0.500010 & \(1/2\) \\
\(3/4\) & \(3/2\) & 0.867341 & 0.993864 & \(1\) \\
\bottomrule
\end{tabular}
\caption{Computed scalar iterates for the skew and convex potential examples.}
\label{tab:scalar}
\end{table}

Take \(X=Y=\R^{48}\), \(C_0=0\), and \(B=\diag(\sigma_i)\),
where the list \((1,1/2,1/4,1/8,1/16,0)\) is repeated eight
times. With \(Y=Y_1\oplus Y_2=\R^{24}\oplus\R^{24}\),
write \(y=(y^{(1)},y^{(2)})\). Use the source and target
maps and the link
\[
 S(x,y^{(1)},y^{(2)})=(x,y^{(1)}/4,y^{(2)}),\qquad
 A(x,y^{(1)},y^{(2)})=y^{(2)},\qquad T=0 .
\]
With the Landweber step \(\gamma=1/2\),
\(W=S(I-\gamma A^*(I-T)A)\) is the block correction in
\eqref{eq:block-model} with
\(D=\diag(\tfrac14 I_{24},\tfrac12 I_{24})\).
Thus \(G\) is diagonal with entries \(\sigma_i^2/(1-d_i)\)
where \(d_i\) is the \(i\)-th diagonal entry of \(D\).
The common solution set \(F=\ker B\oplus\{0\}\) has dimension eight.

Take the starting point \(z_0=0\) and the constant
anchor \(f\equiv(a_X,0)\), where \(a_X\) has every coordinate
equal to \(1/\sqrt{48}\). The selected solution is
\(q=(P_{\ker B}a_X,0)\). For \(\alpha_n=(n+2)^{-1}\),
compare \(r_n=(n+2)^{-\zeta}\) for \(\zeta=0,1/4,1/2,3/4\).
All four runs use the split algorithm \eqref{eq:split-algorithm}
with identical data and the same number of operator evaluations
per iteration. The fixed-\(r\) case uses \(r_n=1\).
For \(R_r(x,y)=(u,v)\) the resolvent calculation is coordinatewise,
\begin{equation}\label{eq:numeric-resolvent}
   u_i=\frac{x_i+r\sigma_i y_i}{1+r^2\sigma_i^2},
   \qquad
   v_i=\frac{y_i-r\sigma_i x_i}{1+r^2\sigma_i^2}.
\end{equation}
The computations use double precision. 

We report the error to the selected solution
\(\mathcal E_n=\norm{z_n-q}\), the normalized equilibrium
residual \(\mathcal R_n=\norm{K R_{r_n}z_n}
=\norm{z_n-R_{r_n}z_n}/r_n\), and the distance
\(\mathcal N_n=\norm{y_n}\) to the split fixed-point set
\(X\oplus\{0\}\). At \(\zeta=1/2\), the critical ratio is
\(c=1\) and Theorem~\ref{thm:critical} gives
\(z_{\mathrm{crit}}=((I+G)^{-1}a_X,0)\).
At \(\zeta=3/4\), the ratio tends to infinity and
Corollary~\ref{cor:critical-general} gives
\(z_{\mathrm{sup}}=(a_X,0)\).

\begin{table}[htbp]
\centering
\begin{tabular}{@{}crrrrr@{}}
\toprule
\(\zeta\) & \(\mathcal E_{10^5}\) &
\(\mathcal R_{10^5}\) & \(\mathcal N_{10^5}\) &
\(\lim\mathcal E_n\) & \(\lim\mathcal R_n\) \\
\midrule
\(0\)   & \(6.94\cdot10^{-4}\) & \(4.89\cdot10^{-5}\) &
          \(2.98\cdot10^{-5}\) & \(0\) & \(0\) \\
\(1/4\) & \(1.63\cdot10^{-1}\) & \(1.21\cdot10^{-2}\) &
          \(4.39\cdot10^{-4}\) & \(0\) & \(0\) \\
\(1/2\) & \(7.54\cdot10^{-1}\) & \(2.39\cdot10^{-1}\) &
          \(5.28\cdot10^{-4}\) & \(0.75377\) & \(0.23919\) \\
\(3/4\) & \(9.10\cdot10^{-1}\) & \(4.67\cdot10^{-1}\) &
          \(6.19\cdot10^{-5}\) & \(0.91287\) & \(0.47117\) \\
\bottomrule
\end{tabular}
\caption{Observed errors and residuals after \(10^5\) updates in the
rank-deficient split model, with their theoretical limits.}
\label{tab:split}
\end{table}

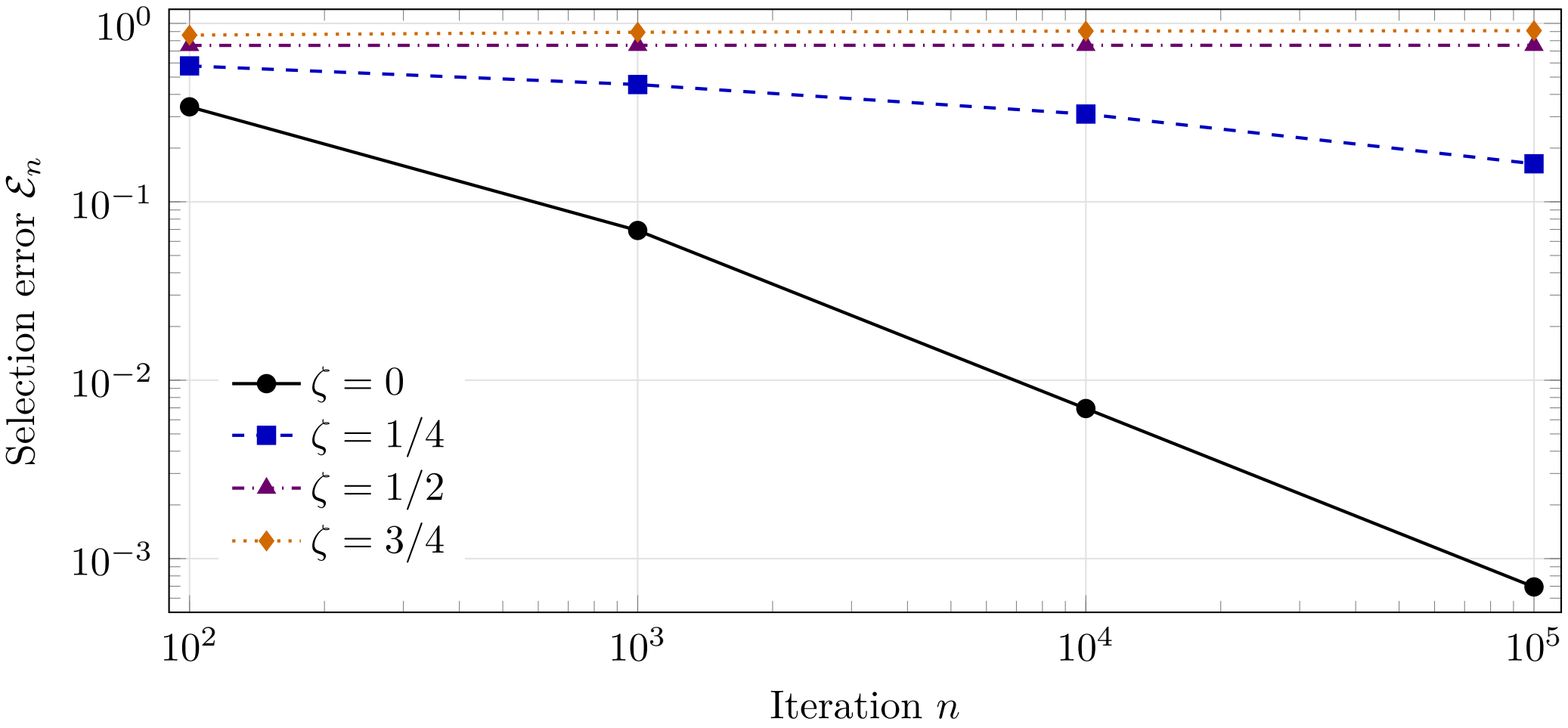
\begin{figure}[htbp]
\centering
\begin{tikzpicture}
\begin{loglogaxis}[
  width=0.86\linewidth,height=2.7in,
  xlabel={Iteration \(n\)},ylabel={Selection error \(\mathcal E_n\)},
  xmin=90,xmax=115000,ymin=0.0005,ymax=1.2,
  xtick={100,1000,10000,100000},
  grid=major,grid style={gray!22},tick label style={font=\small},
  label style={font=\small},legend style={
     at={(0.035,0.06)},anchor=south west,draw=none,
     fill=white,font=\small},legend cell align=left
]
\addplot+[black,mark=*,thick,mark options={solid,draw=black,fill=black}] coordinates
 {(100,0.340722991) (1000,0.0690608397) (10000,0.00693765828) (100000,0.000693828267)};
\addlegendentry{\(\zeta=0\)}
\addplot+[blue!75!black,mark=square*,dashed,thick,
  mark options={solid,draw=blue!75!black,fill=blue!75!black}] coordinates
 {(100,0.577863135) (1000,0.454203672) (10000,0.310359518) (100000,0.163377713)};
\addlegendentry{\(\zeta=1/4\)}
\addplot+[violet!85!black,mark=triangle*,dashdotted,thick,
  mark options={solid,draw=violet!85!black,fill=violet!85!black}] coordinates
 {(100,0.752459281) (1000,0.753759633) (10000,0.753779359) (100000,0.753772937)};
\addlegendentry{\(\zeta=1/2\)}
\addplot+[orange!82!black,mark=diamond*,dotted,thick,
  mark options={solid,draw=orange!82!black,fill=orange!82!black}] coordinates
 {(100,0.859430964) (1000,0.892066055) (10000,0.905483947) (100000,0.910404416)};
\addlegendentry{\(\zeta=3/4\)}
\end{loglogaxis}
\end{tikzpicture}
\caption{Selection error in the split model. Markers show computed
iterates at four checkpoints.}
\label{fig:split}
\end{figure}

Table~\ref{tab:split} reports the final residuals and
Figure~\ref{fig:split} shows the error across four checkpoints.
The critical iterate at \(n=10^5\) is within
\(5.28\cdot10^{-4}\) of \(z_{\mathrm{crit}}\), while its
distance to \(q\) is about \(0.754\). In both regimes with a
positive limiting ratio, the normal distance \(\mathcal N_n\)
tends to zero while the equilibrium residual tends to a positive
value. The fixed-\(r\) run has the smallest error in this test.
The slower decay of the error for \(\zeta=1/4\) illustrates that
admissible vanishing steps can yield strong convergence with
substantial finite-iteration error. These computations test the
predicted limits of the same update across schedules.

\FloatBarrier
\section{Conclusion}

For monotone equilibrium bifunctions, the squared resolvent
scale governs worst-case strong convergence of the viscosity
iteration. Convex potentials and cocoercive fields provide a
first-order descent term that changes the sharp exponent. The
split extension gives independent control of the equilibrium,
source, and target corrections. At the quadratic boundary,
the effective operator \(B^*(I-D)^{-1}B\) describes the
regularized limit in the skew block model. Extending this
critical-limit analysis to fixed-point corrections with arbitrarily
slow decay on the orthogonal complement and to skew operators
with a nonzero compression on the fixed subspace are further
questions raised by the model.

\end{document}